\documentclass[12pt]{aptpub}

\renewcommand{\crnotice}{\hfill{{\small\em

\/}\ {\small}}}

\usepackage{amsmath,amstext,url}

\renewcommand{\authornames}{\underline{\footnotesize }
L.Y. Li. Y.Y. Li
}
\renewcommand{\shorttitle}
{ \underline{{ Moderate deviations for continuous-time branching processes with immigration}}}

\numberwithin{equation}{section} 

\makeatletter \@addtoreset{equation}{section}

\makeatletter \@addtoreset{lemma}{section}

\makeatletter \@addtoreset{theorem}{section}

\makeatletter \@addtoreset{proposition}{section}

\makeatletter \@addtoreset{corollary}{section}

\makeatletter \@addtoreset{remark}{section}

\makeatletter \@addtoreset{definition}{section}

\makeatletter \@addtoreset{example}{section}

\def\E{{\rm E\, }}
\newcommand{\Pp}{\mathbb P}
\newcommand{\Ee}{\mathbb E}
\newcommand{\R}{\mathbb R}
\newcommand{\Var}{\operatorname{Var}}
\newcommand{\cF}{\mathcal F}

\begin{document}

\thispagestyle{firstpg}

\vspace*{1.5pc} \noindent \normalsize\textbf{\Large {Moderate deviations for continuous-time branching processes with immigration}} \hfill
\par

\vspace{12pt}\hspace*{0.75pc}{\small\textrm{\uppercase{Liuyan Li}}}
\hspace{-2pt}$^{*}$, {\small\textit{Guangdong University of Finance and Economics}}

\vspace{12pt} \hspace*{0.75pc}{\small\textrm{\uppercase{Yanyun Li
}}}\hspace{-2pt}$^{**}$, {\small\textit{Central South University }}

\par
\footnote{\hspace*{-0.75pc}$^{*}\,$Postal
address: School of Statistics and Data Science, Guangdong University of Finance and Economics, Guangzhou, 510320, China. E-mail address:
mathlily@gdufe.edu.cn }

\par
\footnote{\hspace*{-0.75pc}$^{**}\,$Postal address:
 School of Mathematics and Statistics, Central
South University, Changsha, 410083, China. E-mail address:
li.yanyun@csu.edu.cn }


\par
\renewenvironment{abstract}{%
\vspace{8pt} \vspace{0.1pc} \hspace*{0.25pc}
\begin{minipage}{14cm}
\footnotesize
{\bf Abstract}\\[1ex]
\hspace*{0.5pc}} {\end{minipage}}
\begin{abstract}
This paper investigates moderate deviations for a
Lotka-Nagaev type estimator in a continuous-time Markov branching
process with immigration. The estimator compensates the immigration
contribution to the conditional mean and is standardized by the exact
conditional variance. Under
exponential moment conditions and a lower deviation assumption, we derive logarithmic
Cram\'er expansions, uniform normal tail approximations, and a
Berry-Esseen bound of order $t^{-1/2}$ for the standardized error.
These results survive studentization by pilot estimators and yield
asymptotic confidence intervals for the one-step mean. Their coverage
remains valid for confidence levels approaching one at a controlled
rate.
 For multiple time points, a standardized martingale
statistic admits analogous expansions under a uniform conditional
Bernstein condition. Moderate deviation principles are established
for both statistics.
\end{abstract}

\vspace*{12pt} \hspace*{2.25pc}
\parbox[b]{26.75pc}{%
}

\par
\normalsize

\renewcommand{\amsprimary}[1]{
     \vspace*{8pt}
     \hspace*{2.25pc}
     \parbox[b]{24.75pc}{\scriptsize
    AMS 2000 Subject Classification: Primary 60J27 Secondary 60J35
     {\uppercase{#1}}}\par\normalsize}
\renewcommand{\ams}[2]{
     \vspace*{8pt}
     \hspace*{2.25pc}
     \parbox[b]{24.75pc}{\scriptsize
     MSC 2020 SUBJECT CLASSIFICATION: PRIMARY
     {\uppercase{#1}}\\ \phantom{
     MSC 2020
     SUBJECT CLASSIFICATION:
     }
    SECONDARY
 {\uppercase{#2}}}\par\normalsize}

\ams{60J80}{60F10}
\par
\vspace{5mm}
 \setcounter{section}{1}
 \setcounter{equation}{0}
 \setcounter{theorem}{0}
 \setcounter{lemma}{0}
 \setcounter{corollary}{0}
\noindent {\large \bf 1. Introduction}
\vspace{3mm}
\par
Cram\'{e}r moderate deviations study the accuracy of Gaussian tail
approximations over expanding deviation ranges. For a suitably normalized random variable $W_n$,
a typical Cram\'{e}r-type moderate deviation result takes the form
\[
\frac{\mathbb{P}(W_n \geq x)}{1-\Phi(x)}
=1+o(1)
\]
uniformly for $0\leq x\leq a_n$, where $a_n\to\infty$ at an appropriate rate and $\Phi$ denotes the standard normal distribution function.
Thus, the Gaussian tail approximation remains valid up to a vanishing relative error even when the deviation level increases and the corresponding tail probability becomes small. Cram\'{e}r moderate deviations thereby extend the central limit theorem beyond fixed deviation levels and connect normal approximations with large deviation
analysis, see Cram\'{e}r \cite{Cramer1938}.

In recent years, this type of deviation analysis has attracted growing attention in the study of branching processes. Grama, Liu and Miqueu \cite{GLM2017} established 
Berry-Esseen bounds and Cram\'{e}r deviation expansions for 
supercritical branching processes in random environments. 
Fan, Hu and Liu \cite{FHL2020} subsequently obtained uniform 
Cram\'{e}r moderate deviations and relaxed some of the conditions 
imposed in the earlier results. For the classical Galton-Watson 
process, Doukhan, Fan and Gao \cite{DFG2023} established 
Cram\'{e}r moderate deviations for the Lotka--Nagaev estimator via 
a martingale approach, while Fan and Shao \cite{FS2023} derived 
self-normalized Cram\'{e}r moderate deviations and Berry-Esseen 
bounds. More recently, Fan and Shao \cite{FS2025} developed 
self-normalized Cram\'{e}r moderate deviation results for 
martingales and presented applications to branching processes in 
random environments.

Despite these developments, most existing moderate deviation results for 
branching processes are concerned with discrete-time models.  Motivated by the above results, in this paper we investigate Cram\'er moderate deviations for continuous-time Markov branching processes. Let $\{X(t)\}_{t\geq0}$ be a time-homogeneous, non-explosive continuous-time
Markov branching process with immigration\cite{AKN72,Har63}, adapted to
$\{\cF_t\}_{t\geq0}$.  Fix an observation lag $h>0$. Conditioned on $\cF_t$, the branching and
immigration properties give
\begin{equation}\label{1.1}
 X(t+h)\ \stackrel =\ \sum_{i=1}^{X(t)}Y_{h,i}+I_h,
\end{equation}
where $Y_{h,1},Y_{h,2},\ldots$ are independent copies of the population at
time $h$ descended from one ancestor, $I_h$ is the population present at the
end of an interval of length $h$ generated by immigration during that
interval, and all variables on the right-hand side are independent of
$\cF_t$.  Put
\begin{equation}\label{1.2}
 M_h=\Ee Y_{h,1},\quad v_h^2=\Var(Y_{h,1})>0,
 \quad b_h=\Ee I_h,\quad \tau_h^2=\Var(I_h).              \end{equation}
Thus
$$
 \Ee[X(t+h)\mid\cF_t]=M_hX(t)+b_h                       
   $$
and
\[
 \Var(X(t+h)\mid\cF_t)=v_h^2X(t)+\tau_h^2.               
\]
If $a>0$ is the Malthusian parameter, then $M_h=e^{ah}$.

The uncompensated ratio $X(t+h)/X(t)$ has conditional bias $b_h/X(t)$.
Accordingly, when $X(t)>0$, define the immigration-compensated 
estimator
\begin{equation}\label{eq:est}
\widehat{M}^{(I)}_{t,h}=\frac{X(t+h)-b_h}{X(t)}
\end{equation}
and its exact standardized error
\begin{equation}\label{1.3}
 R_{t,h}^{(I)}
 :=\frac{X(t+h)-M_hX(t)-b_h}
 {\sqrt{v_h^2X(t)+\tau_h^2}}
 =\frac{X(t)}{\sqrt{v_h^2X(t)+\tau_h^2}}
   \bigl(\widehat M_{t,h}^{(I)}-M_h\bigr).                
\end{equation}
Under exponential-moment conditions on \(Y_h\) and \(I_h\), we obtain Cram\'{e}r expansions for $ R_{t,h}^{(I)}$. As a consequence, we derive a moderate-deviation principle for \( R_{t,h}^{(I)}/a_t\) whenever
$
 a_t\rightarrow\infty
$
and 
$
 \frac{a_t}{\sqrt t}\rightarrow 0
$
as $t\to\infty$. The speed is \(a_t^2\), and the rate function is the Gaussian rate function \(I(x)=x^2/2\). We further consider observations at several equally spaced times. When extinction is impossible, a weighted estimator based on $t_j=t_0+jh$, $j=0,\ldots,n$, leads to a sum of martingale differences whose normalized predictable quadratic variation is exactly one. Under a Bernstein-type moment condition, the martingale Cram\'{e}r expansion of \cite{FanGramaLiu2013} yields a two-sided moderate-deviation estimate that is uniform in the initial observation time \(t_0\). This result gives the direct continuous-time analogue of the corresponding weighted estimator in discrete generations.

The remainder of the paper is organized as follows. Section~2 presents Cram\'{e}r moderate deviations and moderate deviation principles. In Section~3, we apply the moderate deviation results to studentization and the construction of confidence intervals. Preliminary results used in the proofs of the main results are presented in Section~4. Section~5 gives the proofs of theorems and their corollaries.

Throughout the paper, $C$ denotes a positive constant whose value may
change from line to line. For two positive quantities $a$ and $b$, we
write $a\asymp b$ if there exist constants $0<c<C<\infty$ such that
\[
    cb\leq a\leq Cb.
\]
For two sequences $\{a_n\}_{n\geq0}$ and $\{b_n\}_{n\geq0}$, we write
$a_n=O(b_n)$ if $|a_n|/|b_n|$ is bounded as $n\to\infty$, and
$a_n=o(b_n)$ if
    $\frac{a_n}{b_n}\rightarrow0$
     as  $n\to\infty$.
\par
\vspace{5mm}
 \setcounter{section}{2}
 \setcounter{equation}{0}
 \setcounter{theorem}{0}
 \setcounter{lemma}{0}
 \setcounter{definition}{0}
 \setcounter{corollary}{0}
\noindent {\large \bf 2. Moderate deviation results}
 \vspace{3mm}
\par
\begin{assumption} [lower deviation]\label{ass:lower}
There exist constants $\iota,C_0,c_0>0$ such that
\begin{equation}\label{as1}
 \Pp\{X(t)\leq \iota t\}\leq C_0e^{-c_0t}                     
\end{equation}
for all sufficiently large $t$.
\end{assumption}
\begin{remark}
 Condition \eqref{as1} indicates 
that the probability that the population remains below a linear level decays
exponentially in time. It is stronger than the mere divergence of
$X(t)$ and is not implied by non-explosiveness. The next proposition
reduces it to standard, verifiable ingredients. 
\end{remark}

\begin{proposition}\label{prop:ld}
Suppose that immigration events form a Poisson process of rate $r>0$,
that the batch size $J$ satisfies $q:=\Pp(J\geq1)>0$, and write
$\rho:=rq>0$ for the effective immigration rate. Let $Z(u)$ denote the
population at time $u$ descended from one ancestor in the absence of
immigration. Assume that the branching mechanism is supercritical, and
that its offspring law $\xi$ satisfies
\begin{equation}\label{eq:xlogx}
\Ee\big[\xi\log^{+}\xi\big]<\infty .
\end{equation}
Then there exist constants $b,C_0,c_0>0$ such that \eqref{as1} holds.
\end{proposition}

\begin{remark}\label{rem:ld}
The growth condition is essentially sharp within the classical regimes.
(i) In the critical finite-variance case with finite mean immigration,
$X(t)/t$ converges to a non-degenerate Gamma-type limit whose
distribution assigns positive mass to $[0,\iota]$ for every $\iota>0$. Hence
$\liminf\limits_{t\to\infty}\Pp\{X(t)\leq \iota t\}>0$ and \eqref{as1} fails.
(ii) In the subcritical case with a positive-recurrent immigration
mechanism, $\Pp\{X(t)\leq \iota t\}\to1$ for every
$\iota>0$. (iii) For a supercritical process without immigration and with
extinction probability $q>0$, we have
$\Pp\{X(t)\leq \iota t\}\geq q$ for all large $t$, condition \eqref{as1}
then fails unconditionally, although it may hold conditionally on
survival or for offspring laws with $\Pp(\xi=0)=0$.
\end{remark}
Under Assumption~\ref{ass:lower}, we obtain the following moderate deviation result for $R_{t,h}^{(I)}$.
\begin{theorem}\label{thm:cramer}
Suppose Assumption~\ref{ass:lower} holds and
\begin{equation}\label{2.2}
 \Ee [e^{\kappa_1Y_{h,1}}]<\infty,
 \qquad \Ee [e^{\kappa_2I_h}]<\infty                     
\end{equation}
 for some
$\kappa_1,\kappa_2>0$. Then, uniformly for $0\leq x=o(\sqrt t)$,
\begin{equation}\label{2.3}
 \left|\log
 \frac{\Pp(R_{t,h}^{(I)}\geq x)}{1-\Phi(x)}\right|
 \leq \mathcal{C}_h\frac{1+x^3}{\sqrt t}                           \end{equation}
and
\begin{equation}\label{2.4}
 \left|\log
 \frac{\Pp(R_{t,h}^{(I)}\leq-x)}{\Phi(-x)}\right|
 \leq \mathcal{C}_h\frac{1+x^3}{\sqrt t}                          \end{equation}
as $t\to\infty$, where $\Phi$ denotes the distribution function of the standard normal
distribution, the constants $\mathcal{C}_h$ may depend on $h$, but not on $t$ or $x$.
In particular,
\begin{equation}\label{2.5}
 \frac{\Pp(R_{t,h}^{(I)}\geq x)}{1-\Phi(x)}=1+o(1),
 \qquad
 \frac{\Pp(R_{t,h}^{(I)}\leq-x)}{\Phi(-x)}=1+o(1)       \end{equation}
uniformly for $0\leq x=o(t^{1/6})$ as $t\to\infty$.
\end{theorem}

\par
\begin{theorem}\label{th2.3} Suppose that $X(0)=1$, that Assumption \ref{ass:lower} holds and that
$\Ee\!\left[X(1)^{2+\delta}\right]<\infty$ for some $\delta>0$.
 Then 
\begin{equation}\label{2.7a}
\left|\log\dfrac{\Pp(R_{t,h}^{(I)}\geq x)}{1-\Phi(x)}\right|=O\left(\dfrac{1+x^{2+\delta}}{t^{\delta/2}}\right)
\end{equation} 
and
\begin{equation}\label{2.7}
\left|\log\dfrac{\Pp(R_{t,h}^{(I)}\leq -x)}{\Phi(-x)}\right|=O\left(\dfrac{1+x^{2+\delta}}{t^{\delta/2}}\right)
\end{equation}
hold uniformly for $0\leq x=o(\sqrt{t})$ as $t\to\infty$. In particular, 
\begin{equation}\label{2.8}
\dfrac{\Pp(R_{t,h}^{(I)}\geq x)}{1-\Phi(x)}=1+o(1)\quad \text{and} \quad \dfrac{\Pp(R_{t,h}^{(I)}\leq -x)}{\Phi(-x)}=1+o(1)
\end{equation}
hold uniformly for $0\leq x=o(t^{\delta/(4+2\delta)})$ as $t\to\infty$. 
\end{theorem}
\par
\begin{corollary}[moderate deviation principle]\label{cor:mdp}
Under the assumptions of Theorem~\ref{thm:cramer}, let $a_t\to\infty$ and
$a_t/\sqrt t\to0$ as $t\to\infty$. Then $R_{t,h}^{(I)}/a_t$ satisfies an MDP with speed $a_t^2$ and rate function
$I(x)=x^2/2$.  Namely, for every Borel set $B\subset\mathbb R$,
\begin{align}
 -\inf_{x\in B^\circ}\frac{x^2}{2}
 &\leq\liminf_{t\to\infty}\frac1{a_t^2}
       \log\Pp(R_{t,h}^{(I)}/a_t\in B)
       \nonumber\\
 &\leq\limsup_{t\to\infty}\frac1{a_t^2}
       \log\Pp(R_{t,h}^{(I)}/a_t\in B)
 \leq-\inf_{x\in\overline B}\frac{x^2}{2}.             
\label{2.8a}
\end{align}
Here, $B^\circ$ and $\overline{B}$ denote the interior and the closure
of $B$, respectively.
\end{corollary}
\par
\begin{corollary}[Berry-Esseen bound]\label{cor:be}
Suppose Assumption \ref{ass:lower} holds and
\begin{equation}\label{eq:third}
\Ee[|Y_{h,1}-M_h|^3]+\Ee[|I_h-b_h|^3]<\infty .
\end{equation}
Then there is a constant $C_h>0$ such that, for all sufficiently
large $t$,
\begin{equation}\label{eq:be}
\sup_{x\in\R}
\big|\Pp(R^{(I)}_{t,h}\leq x)-\Phi(x)\big|
\leq\frac{C_h}{\sqrt{t}}.
\end{equation}
\end{corollary}

\begin{remark}\label{rem:be}
Corollary \ref{cor:be} relaxes the Cram\'er condition in Theorem \ref{thm:cramer} to a third-moment condition.
The rate $t^{-1/2}$ matches the classical Berry-Esseen rate for
i.i.d.\ sums with finite third moments. The immigration changes
only the constant. The bound in \eqref{eq:be} is uniform over the whole real line,
including deviation levels growing with $t$, which is the typical
advantage of the Kolmogorov formulation over the relative error
formulation \eqref{2.5}.
\end{remark}

\par
Let $t_j=t_0+jh$, $j=0,\ldots,n$, and write $X_j=X(t_j)$.  Define
\begin{equation}\label{2.10}
 D_{j+1}=X_{j+1}-M_hX_j-b_h,
 \qquad V_j=v_h^2X_j+\tau_h^2.                            \end{equation}
 Conditionally on $\mathcal{F}_{t_j}$, we have
$
    D_{j+1}
    \overset{d}{=}
    \sum_{i=1}^{X_j}(Y_{h,i}-M_h)+(I_h-b_h),
$
where the variables on the right-hand side are independent.
Then
\begin{equation}\label{2.11}
 \Ee[D_{j+1}\mid\mathcal{F}_{t_j}]=0,
 \qquad \Ee[D_{j+1}^2\mid\mathcal{F}_{t_j}]=V_j.                \end{equation}
Assume $\tau_h^2>0$ and define
\begin{equation}\label{2.12}
 H_{t_0,n,h}^{(I)}
 :=\frac1{\sqrt n}\sum_{j=0}^{n-1}\frac{D_{j+1}}{\sqrt{V_j}}. 
 \end{equation}
 The positive immigration variance prevents a
degenerate denominator when $X_j=0$.

 Thus $H_{t_0,n,h}^{(I)}$ is a standardized martingale. Under the following assumption, we have a moderate deviation result with respect to $H_{t_0,n,h}^{(I)}$.
\begin{assumption}
\label{ass:bernstein}
There is a constant $K_h>0$ such that, for all integers $r\geq3$ and all
$j\geq0$,
\begin{equation}\label{2.13}
 \left|\Ee\left[
 \left.\left(\frac{D_{j+1}}{\sqrt{V_j}}\right)^r
 \right|\mathcal{F}_{t_j}\right]\right|
 \leq\frac12 r!K_h^{r-2}.                               \end{equation}
\end{assumption} 

\begin{theorem}\label{thm:weighted}
Under Assumption~\ref{ass:bernstein}, uniformly in $t_0\geq0$ and for
$0\leq x=o(\sqrt n)$,
\begin{equation}\label{2.14}
\left|\log\dfrac{\Pp(H_{t_0,n,h}^{(I)}\geq x)}{1-\Phi(x)}\right|=O\left(\dfrac{x^3}{\sqrt{n}}+(1+x)\dfrac{\log n}{\sqrt{n}}\right)
\end{equation}
and 
\begin{equation}\label{2.15}
\left|\log\dfrac{\Pp(H_{t_0,n,h}^{(I)}\leq -x)}{\Phi(-x)}\right|=O\left(\dfrac{x^3}{\sqrt{n}}+(1+x)\dfrac{\log n}{\sqrt{n}}\right).
\end{equation}
 In particular, uniformly in $t_0\geq0$ and for $0\leq x=o(n^{1/6})$,
\begin{equation}\label{2.16}
\dfrac{\Pp(H_{t_0,n,h}^{(I)}\geq x)}{1-\Phi(x)}=1+o(1)\quad \text{and} \quad \dfrac{\Pp(H_{t_0,n,h}^{(I)}\leq -x)}{\Phi(-x)}=1+o(1).
\end{equation}
\end{theorem}
\begin{remark}
Assumption~\ref{ass:bernstein} is a conditional Bernstein-type moment
condition for the standardized innovations. It is satisfied
when the centered one-ancestor population $Y_{h,1}-M_h$ and the centered
immigration contribution $I_h-b_h$ satisfy Bernstein moment bounds. More
precisely, suppose that there exists a constant $L_h>0$ such that, for all
integers $r\geq3$,
$$
    \mathbb{E}[|Y_{h,1}-M_h|^r]
    \leq
    \frac12 r!L_h^{r-2}v_h^2
    \quad
\text{and}
    \quad
    \mathbb{E}[|I_h-b_h|^r]
    \leq
    \frac12 r!L_h^{r-2}\tau_h^2.
$$
Then \eqref{2.13} follows from standard Bernstein moment inequalities for sums of independent centered
random variables.
\end{remark}

\begin{remark}\label{re2.5}
The statistic \eqref{2.12}  uses the exact conditional variance. No lower deviation
assumption on $X_j$ is needed for Theorem \ref{thm:weighted}.
The assumption that the process is supercritical is not necessary. If $b_h$, $v_h^2$, or $\tau_h^2$ are unknown, replacing them
by estimators requires a separate studentization argument. This is
provided in Section 3.
\end{remark}
\par
Theorem \ref{thm:weighted} implies the following moderate deviation principle result. 
\begin{corollary}\label{cor:3.1}
Under the assumptions of Theorem~\ref{thm:weighted}, let $\{a_n\}_{n\geq 1}$ be any
sequence of positive real numbers satisfying
$a_n\to\infty$ and
$\frac{a_n}{\sqrt{n}}\to 0$
as $n\to\infty$.
Then, for each Borel set $B\subset\mathbb{R}$,
\begin{align}
-\inf_{x\in B^\circ}\frac{x^2}{2}
&\leq
\liminf_{n\to\infty}
\frac{1}{a_n^2}
\log\mathbb{P}\left(
\frac{H_{t_0,n,h}^{(I)}}{a_n}\in B
\right)
\nonumber\\
&\leq
\limsup_{n\to\infty}
\frac{1}{a_n^2}
\log\mathbb{P}\left(
\frac{H_{t_0,n,h}^{(I)}}{a_n}\in B
\right)
\leq
-\inf_{x\in\overline{B}}\frac{x^2}{2}.
\label{2.17}
\end{align}
\end{corollary}

\par
\vspace{5mm}
 \setcounter{section}{3}
 \setcounter{equation}{0}
 \setcounter{theorem}{0}
 \setcounter{lemma}{0}
 \setcounter{proposition}{0}
 \setcounter{definition}{0}
 \setcounter{corollary}{0}
 \renewcommand{\thesubsection}{\arabic{section}.\arabic{subsection}}
\noindent {\large \bf 3. Applications to studentization and confidence intervals
}
 \vspace{3mm}
\par
\label{sec:student}
\subsection{Studentization with pilot estimators}
In practice $b_h$, $v_h^2$, and $\tau_h^2$ are usually unknown. As
noted in Remark \ref{re2.5}, replacing them by estimators destroys
the exact conditional standardization, and a separate argument is
needed to show that the estimation error is negligible on the moderate
deviation scale. We give such an argument here, based on a pilot
sample of independent one-lag transitions.

Suppose that a calibration experiment provides $m$ i.i.d.\ copies
$\{(Y_h^{(j)},I_h^{(j)})\}_{1\leq j\leq m}$ of the pair $(Y_{h,1},I_h)$,
independent of $\cF_{t+h}$. For instance, one-ancestor families and
immigration clusters extracted from an auxiliary observation window.
Define the empirical moments
\begin{equation}\label{eq:pilot}
\widehat{b}_h=\frac1m\sum_{j=1}^m I_h^{(j)},
\qquad
\widehat{\tau}_h^2=\frac1m\sum_{j=1}^m\big(I_h^{(j)}-\widehat{b}_h\big)^2,
\qquad
\widehat{v}_h^2=\frac1m\sum_{j=1}^m\big(Y_h^{(j)}-\overline{Y}\big)^2,
\end{equation}
where $\overline{Y}=m^{-1}\sum_{j=1}^mY_h^{(j)}$, and the studentized
statistic
\begin{equation}\label{eq:stud}
\widehat{R}^{(I)}_{t,h}
=\frac{X(t+h)-M_hX(t)-\widehat{b}_h}
{\sqrt{\widehat{v}_h^2X(t)+\widehat{\tau}_h^2}}.
\end{equation}

\begin{assumption}[pilot concentration]\label{ass:pilot}
There exist constants $c_\star,C_\star>0$ and a sequence
$\varepsilon_m\downarrow0$ with $\varepsilon_m=O(m^{-1/3})$ such that,
for each $\theta\in\{b_h,v_h^2,\tau_h^2\}$,
\begin{equation}\label{eq:pilotconc}
\Pp\big(|\widehat{\theta}-\theta|>\varepsilon_m\big)
\leq C_\star e^{-c_\star m^{1/3}}.
\end{equation}
\end{assumption}
\begin{proposition}\label{prop:pilot}
Under \eqref{2.2}, the moment estimators \eqref{eq:pilot}
satisfy Assumption \ref{ass:pilot}.
\end{proposition}
\begin{theorem}[studentized tail equivalence]\label{thm:stud}
Suppose Assumptions \ref{ass:lower} and \ref{ass:pilot} and condition
\eqref{2.2} hold, and let $m=m_t\to\infty$ as $t\to\infty$.
Then, uniformly for $0\leq x=o(\min\{t,m\}^{1/6})$,
\begin{equation}\label{eq:stequiv}
\frac{\Pp(\widehat{R}^{(I)}_{t,h}\geq x)}{1-\Phi(x)}=1+o(1)
\quad \text{and} \quad 
\frac{\Pp(\widehat{R}^{(I)}_{t,h}\leq -x)}{\Phi(-x)}=1+o(1).
\end{equation}
\end{theorem}
\subsection{Applications to construction of confidence intervals}
 \vspace{3mm}
 \par
The following result applies Theorems \ref{thm:cramer} and
\ref{thm:stud} to construct
asymptotic confidence intervals for $M_h$, based on the estimator
$\widehat{M}^{(I)}_{t,h}$ defined in \eqref{eq:est}.
 \begin{proposition}[asymptotic coverage]\label{prop:ci}
Let $\gamma_t\in(0,1)$ and $z_{1-\gamma_t/2}=\Phi^{-1}(1-\gamma_t/2)$.
Suppose the assumptions of Theorem \ref{thm:cramer} hold and
$|\log\gamma_t|=o(t^{1/3})$. Then the interval
\begin{equation}\label{eq:ci}
I_t=\Big[\,
\widehat{M}^{(I)}_{t,h}
-\frac{z_{1-\gamma_t/2}}{X(t)}\sqrt{v_h^2X(t)+\tau_h^2}\,,\ 
\widehat{M}^{(I)}_{t,h}
+\frac{z_{1-\gamma_t/2}}{X(t)}\sqrt{v_h^2X(t)+\tau_h^2}
\,\Big]
\end{equation}
satisfies
\begin{equation}\label{eq:cov}
\Pp\big(M_h\in I_t\big)=1-\gamma_t\big(1+o(1)\big)
\qquad(t\to\infty).
\end{equation}
If, in addition, Assumption \ref{ass:pilot} holds and
$|\log\gamma_t|=o(\min\{t,m\}^{1/3})$, the same conclusion holds for the
feasible interval $\widehat I_t$ obtained from \eqref{eq:ci} by replacing
$b_h,v_h^2,\tau_h^2$ with their pilot estimators, both in the point
estimator and in the width.
\end{proposition}
\par
\vspace{5mm}
 \setcounter{section}{4}
 \setcounter{equation}{0}
 \setcounter{theorem}{0}
 \setcounter{lemma}{0}
 \setcounter{definition}{0}
 \setcounter{corollary}{0}
\noindent {\large \bf 4. Preliminaries}
 \vspace{3mm}
\par
The following lemma is a key ingredient in the proof of Theorem \ref{thm:cramer} and follows the classical conjugate measure approach
to Cram\'er expansions, see Petrov \cite{Petrov1975}
and Fan, Grama and Liu \cite{FanGramaLiu2013}. 

\begin{lemma}\label{lem:conditional}
Let $Y_1,Y_2,\ldots$ be i.i.d. with mean $M$, variance $v^2>0$, and let $I$
be independent of them, with mean $b$ and variance $\tau^2$.  Suppose that $Y_1$ and $I$ are nonnegative,
$$
 \Ee [e^{\kappa_1Y_1}]<\infty,
 \qquad \Ee [e^{\kappa_2I}]<\infty                         $$
for some $\kappa_1,\kappa_2>0$.  For $k\geq 1$, set
\[
 T_k=\frac{\sum_{i=1}^k(Y_i-M)+(I-b)}{\sqrt{kv^2+\tau^2}}.
\]
There are constants $C>0$ and $\alpha>0$ such that, uniformly for
$0\leq x\leq\alpha\sqrt{k}$,
\begin{equation}\label{5.1}
 \left|\log\frac{\Pp(T_k\geq x)}{1-\Phi(x)}\right|
 \leq C\frac{1+x^3}{\sqrt{k}}                            \end{equation}
and
\begin{equation}\label{5.2}
 \left|\log\frac{\Pp(T_k\leq-x)}{\Phi(-x)}\right|
 \leq C\frac{1+x^3}{\sqrt{k}}.                           \end{equation}
The same estimates consequently hold uniformly for $x=o(\sqrt{k})$.
\end{lemma}
\par
\begin{proof}
Let
\[
    \mathcal{T}_k(\lambda)=\log\mathbb{E} [e^{\lambda T_k}].
\]
Introduce the conjugate probability measure $\mathbb{P}_\lambda$ by
\[
    \frac{d\mathbb{P}_\lambda}{d\mathbb{P}}
    =\frac{e^{\lambda T_k}}{\mathbb{E} [e^{\lambda T_k}]},
\]
where $\mathbb{P}_\lambda$  depends on $k$.
Set $I_k(x)=\lambda x-\mathcal{T}_k(\lambda)$. We obtain
\begin{equation}\label{5.9}
\begin{aligned}
    \mathbb{P}(T_k\geq x)
    =\mathbb{E}_\lambda
    \left[
        e^{-\lambda T_k+\mathcal{T}_k(\lambda)}
        \mathbf{1}_{\{T_k\geq x\}}
    \right] 
    &=
    e^{-I_k(x)}
    \mathbb{E}_\lambda
    \left[
        e^{-\lambda(T_k-x)}
        \mathbf{1}_{\{T_k\geq x\}}
    \right].
\end{aligned}
\end{equation}
We first estimate $I_k(x)$, and then turn to the expectation
$
\mathbb{E}_\lambda
    \left[
        e^{-\lambda(T_k-x)}
        \mathbf{1}_{\{T_k\geq x\}}
    \right].
$
Put
\[
    \xi_i=Y_i-M,\qquad \eta=I-b,
    \qquad
    B_k^2=kv^2+\tau^2.
\]
Then
\[
    T_k=\frac{\sum_{i=1}^k\xi_i+\eta}{B_k},
    \qquad
    \mathbb{E} [T_k]=0,
    \qquad
    \operatorname{Var}(T_k)=1.
\]
Since $Y_1$ and $I$ are nonnegative, the fact that $
 \Ee [e^{\kappa_1Y_1}]<\infty
$ and $\Ee [e^{\kappa_2I}]<\infty                         $ implies that
$
    \mathbb{E} [e^{\kappa_0|\xi_1|}]<\infty
 $
 and 
 $
    \mathbb{E} [e^{\kappa_0|\eta|}]<\infty
$
for some $\kappa_0>0$. For $s\in[-\kappa_0,\kappa_0]$,
let
\[
    K_\xi(s)=\log\mathbb{E} [e^{s\xi_1}],
    \qquad
    K_\eta(s)=\log\mathbb{E} [e^{s\eta}].
\]
Then $K_\xi(s)$ and $K_\eta(s)$ are three times continuously differentiable in a neighborhood of the origin. Since
\[
    K_\xi(0)=K_\xi'(0)=0,\qquad K_\xi''(0)=v^2,
\]
and
\[
    K_\eta(0)=K_\eta'(0)=0,\qquad K_\eta''(0)=\tau^2,
\]
Taylor's theorem implies that, for some $s_0\in(0,\kappa_0)$ and
$|s|\leq s_0$,
\[
\begin{aligned}
    K_\xi(s)
        &=\frac{v^2s^2}{2}+O(|s|^3),\qquad
    K_\xi'(s)
        &=v^2s+O(s^2),\qquad
    K_\xi''(s)
        &=v^2+O(|s|),
\end{aligned}
\]
and the analogous estimates hold for $K_\eta$, with $v^2$
replaced by $\tau^2$. 
By independence,
\[
    \mathcal{T}_k(\lambda)
    =
    kK_\xi\left(\frac{\lambda}{B_k}\right)
    +
    K_\eta\left(\frac{\lambda}{B_k}\right).
\]
Since $B_k^2=kv^2+\tau^2\geq kv^2$, the preceding Taylor
expansions yield, uniformly for $|\lambda|\leq c\sqrt{k}$,
where $c>0$ is sufficiently small,
\begin{equation}\label{5.3}
    \mathcal{T}_k(\lambda)
        =\frac{\lambda^2}{2}
          +O\left(\frac{|\lambda|^3}{\sqrt{k}}\right),\ \ 
    \mathcal{T}_k'(\lambda)
        =\lambda
          +O\left(\frac{\lambda^2}{\sqrt{k}}\right),\ \ 
    \mathcal{T}_k''(\lambda)
        =1
          +O\left(\frac{|\lambda|}{\sqrt{k}}\right).
\end{equation}
Indeed, 
$$
\mathcal{T}_k(\lambda)
=
\frac{(kv^2+\tau^2)\lambda^2}{2B_k^2}
+
O\left(
    \frac{(k+1)|\lambda|^3}{B_k^3}
\right)
=
\frac{\lambda^2}{2}
+
O\left(\frac{|\lambda|^3}{\sqrt{k}}\right).
$$
 Let
$0\leq x\leq\alpha\sqrt{k}$, where $\alpha>0$ is sufficiently
small and $\alpha< c$. Since $\mathcal{T}_k''(\lambda)$ is bounded away from zero in this
range, there exists a unique $\lambda=\lambda(x)\in[0,c\sqrt{k}]$ satisfying
the equation $
    \mathcal{T}_k'(\lambda)=x.
$
By \eqref{5.3}, we have
$
    x=\lambda+
    O\left(\frac{\lambda^2}{\sqrt{k}}\right).
$
Choosing $\alpha>0$ sufficiently small, we have
$\lambda\asymp x$ uniformly for
$0\leq x\leq\alpha\sqrt{k}$. It follows that
\begin{equation}\label{5.4}
    \lambda
    =
    x+
    O\left(\frac{x^2}{\sqrt{k}}\right),
\end{equation}
which implies that the Cram\'er transform
$
    I_k(x)=\lambda x-\mathcal{T}_k(\lambda)
$
satisfies
\begin{equation}\label{5.5}
    I_k(x)
    =
    \frac{x^2}{2}
    +
    O\left(\frac{x^3}{\sqrt{k}}\right).
\end{equation}
\par
Next, we estimate the expectation
$
\mathbb{E}_\lambda
    \left[
        e^{-\lambda(T_k-x)}
        \mathbf{1}_{\{T_k\geq x\}}
    \right].
$ Writing $s=\lambda/B_k$, we have
$
    \frac{d\mathbb{P}_\lambda}{d\mathbb{P}}
    =\frac{e^{\lambda T_k}}{\mathbb{E} [e^{\lambda T_k}]}
=
     \frac{e^{s\eta}}{\mathbb{E} e^{s\eta}}\prod\limits_{i=1}^k
    \frac{e^{s\xi_i}}{\mathbb{E} [e^{s\xi_i}]}.
$
Hence $\xi_1,\ldots,\xi_k,\eta$ remain independent under
$\mathbb{P}_\lambda$. By the definition of $\mathbb{P}_\lambda$, we have
\[
    \mathbb{E}_\lambda [T_k]=\frac{\mathbb{E} [T_ke^{\lambda T_k}]}{\mathbb{E} [e^{\lambda T_k}]}=\frac{d}{d\lambda}\log\mathbb{E} [e^{\lambda T_k}]=\mathcal{T}_k'(\lambda)=x,
    \qquad
    \operatorname{Var}_\lambda(T_k)=\mathcal{T}_k''(\lambda).
\]
Set
\[
    \sigma_k^2:=\mathcal{T}_k''(\lambda),
    \qquad
    U_k:=\frac{T_k-\mathbb{E}_\lambda [T_k]}{\sigma_k}=\frac{T_k-x}{\sigma_k}.
\]
By \eqref{5.3}-\eqref{5.4},
\begin{equation}
\label{5.7}
    \sigma_k^2
    =
    1+O\left(\frac{x}{\sqrt{k}}\right).
\end{equation}
Let
\[
    \widetilde{\xi}_i
    =
    \xi_i-\mathbb{E}_\lambda[\xi_i],
    \qquad
    \widetilde{\eta}
    =
    \eta-\mathbb{E}_\lambda[\eta].
\]
Since $|s|=|\lambda/B_k|\leq \kappa_0$,
 choose $s_1<\kappa_0$ and use the
exponential moment assumption,
\[
    \sup_{|s|\leq s_1}
    \mathbb{E}\big[|\xi_1|^3e^{s\xi_1}\big]
    +
    \sup_{|s|\leq s_1}
    \mathbb{E}\big[|\eta|^3e^{s\eta}\big]
    <\infty.
\]
Since $\mathbb{E}[\xi_1]=\mathbb{E}[\eta]=0$, Jensen's
inequality gives
    $\mathbb{E}[e^{s\xi_1}]\geq1$ and 
    $\mathbb{E}[e^{s\eta}]\geq1$, and thus
$$
\mathbb{E}_\lambda[|\xi_1|^3]
    +
    \mathbb{E}_\lambda[|\eta|^3]
=\frac{\mathbb{E}\big[|\xi_1|^3e^{s\xi_1}\big]
    }{\mathbb{E}[e^{s\xi_1}]}
    +
\frac{\mathbb{E}\big[|\eta|^3e^{s\eta}\big]
    }{\mathbb{E}[e^{s\eta}]}\leq C
    $$ 
Hence, using
$|a-b|^3\leq4(|a|^3+|b|^3)$, uniformly for $0\leq x\leq\alpha\sqrt{k}$,
\[
    \mathbb{E}_\lambda[|\widetilde{\xi}_i|^3]
    +
    \mathbb{E}_\lambda[|\widetilde{\eta}|^3]
    =\mathbb{E}_\lambda[|\xi_i-\mathbb{E}_\lambda[\xi_i]|^3]
    +
    \mathbb{E}_\lambda[|\eta-\mathbb{E}_\lambda[\eta]|^3]
    \leq C.
\]
By $T_k=\frac{\sum_{i=1}^k\xi_i+\eta}{B_k}$, $B_k^2=kv^2+\tau^2$ and \eqref{5.7}, we obtain
\[
k\operatorname{Var}_\lambda(\xi_1)
    +
    \operatorname{Var}_\lambda(\eta)
    =
    B_k^2\sigma_k^2
    \asymp k.
\]
This implies that 
 $$
 U_k=\frac{T_k-\mathbb{E}_\lambda [T_k]}{\sigma_k}
=\frac{\sum_{i=1}^k\widetilde{\xi}_i+\widetilde{\eta}}{B_k\sigma_k}
=\frac{\sum_{i=1}^k\widetilde{\xi}_i+\widetilde{\eta}}{\sqrt{k\operatorname{Var}_\lambda(\xi_1)
    +
    \operatorname{Var}_\lambda(\eta)}}.
 $$Therefore, by the Berry-Esseen theorem for sums of independent,
not necessarily identically distributed, random variables
(see, e.g., \cite{Petrov1975}), we obtain
\begin{equation}\label{5.8}
    \sup_{y\in\mathbb{R}}
    \left|
        \mathbb{P}_\lambda(U_k\leq y)-\Phi(y)
    \right|
    \leq
    C
    \frac{
        k\mathbb{E}_\lambda[|\widetilde{\xi}_1|^3]
        +
        \mathbb{E}_\lambda[|\widetilde{\eta}|^3]
    }{
        \left[
            k\operatorname{Var}_\lambda(\xi_1)
            +
            \operatorname{Var}_\lambda(\eta)
        \right]^{3/2}
    }
    \leq
    \frac{C}{\sqrt{k}}.
\end{equation}
Let $F_{k,\lambda}$ denote the distribution function of $U_k$ and \[
    a_k=\lambda\sigma_k.
\]
Then, 
\[
\begin{aligned}
    \mathbb{E}_\lambda
    \left[
        e^{-\lambda(T_k-x)}
        \mathbf{1}_{\{T_k\geq x\}}
    \right]
    =\mathbb{E}_\lambda
    \left[
        e^{-a_kU_k}
        \mathbf{1}_{\{U_k\geq 0\}}
    \right]
    =
    \int_0^\infty e^{-a_ky}\,dF_{k,\lambda}(y).
\end{aligned}
\]
By \eqref{5.8} and integration by parts, the right side
\[
    \int_0^\infty e^{-a_ky}\,dF_{k,\lambda}(y)
    =
    \int_0^\infty e^{-a_ky}\,d\Phi(y)
    +
    O(k^{-1/2})
    =
    e^{a_k^2/2}[1-\Phi(a_k)]
    +
    O(k^{-1/2}).
\]
Thus 
\begin{equation}\label{5.11}
    \mathbb{E}_\lambda
    \left[
        e^{-\lambda(T_k-x)}
        \mathbf{1}_{\{T_k\geq x\}}
    \right]
    =e^{a_k^2/2}[1-\Phi(a_k)]
    +
    O(k^{-1/2})
    =:
    \Theta(a_k)+O(k^{-1/2}),
\end{equation}
where
\[
    \Theta(z)
    =
    e^{z^2/2}[1-\Phi(z)].
\]
To estimate 
$
\mathbb{E}_\lambda
    \left[
        e^{-\lambda(T_k-x)}
        \mathbf{1}_{\{T_k\geq x\}}
    \right]
$, it is sufficient to estimate  
$\Theta(a_k)$. 
By the standard Mills inequalities, we have 
\[
    \Theta(z)\asymp\frac{1}{1+z}.
\]
Recall that $a_k=\lambda\sigma_k.$ By \eqref{5.7}, 
$
\sigma_k=\sqrt{1+O\left(\frac{x}{\sqrt{k}}\right)}
=1+O\left(\frac{x}{\sqrt{k}}\right).
$
This together with \eqref{5.4} gives 
\begin{equation}
\label{5.10}
    a_k
    =\left(x+
    O\left(\frac{x^2}{\sqrt{k}}\right)\right)\left(1+O\left(\frac{x}{\sqrt{k}}\right)\right)
    =
    x+O\left(\frac{x^2}{\sqrt{k}}\right),
\end{equation}
and thus
$
    a_k-x
    =
    O\left(\frac{x^2}{\sqrt{k}}\right).
$
Since $0\leq x\leq\alpha\sqrt{k}$, by choosing $\alpha>0$
sufficiently small, we have
$
1+a_k\asymp 1+x.
$
Hence
\[
    \frac{1}{\Theta(a_k)}
    =
    O(1+a_k)
    =
    O(1+x),
\]
which implies that
\begin{equation}
\label{5.13}
    \Theta(a_k)+O(k^{-1/2})
    =
    \Theta(a_k)
    \left[
        1+
        O\left(
            \frac{1}{\sqrt{k}\,\Theta(a_k)}
        \right)
    \right] 
    =
    \Theta(a_k)
    \left[
        1+
        O\left(\frac{1+x}{\sqrt{k}}\right)
    \right].
\end{equation}
Combining \eqref{5.9}, \eqref{5.11}, \eqref{5.13}  and using
$
    1-\Phi(x)
    =
    e^{-x^2/2}\Theta(x),
$
we obtain
\[
\begin{aligned}
    \log
    \frac{\mathbb{P}(T_k\geq x)}{1-\Phi(x)}
    &=
    -I_k(x)+\frac{x^2}{2}
    +
    \log\frac{\Theta(a_k)}{\Theta(x)}
    +
    O\left(\frac{1+x}{\sqrt{k}}\right).
\end{aligned}
\]
 Since
$
    \log\Theta(z)
    =
    \frac{z^2}{2}
    +
    \log\{1-\Phi(z)\},
$
we have
$
    \frac{d}{dz}\log\Theta(z)
    =
    z-\frac{\phi(z)}{1-\Phi(z)},
$
where
$
    \phi(z)
    =
    \frac{1}{\sqrt{2\pi}}e^{-z^2/2}.
$
This together with
$
    z
    \leq
    \frac{\phi(z)}{1-\Phi(z)}
    \leq
    z+\frac{1}{z}
$,
$z>0,$
gives that there exists a constant $C>0$ such that
$
    \left|
        \frac{d}{dz}\log\Theta(z)
    \right|
    \leq C,
    $
    $z\geq0.
$
Therefore, by the mean value theorem and \eqref{5.10},
\begin{equation}
\label{5.12}
       \left|
        \log\frac{\Theta(a_k)}{\Theta(x)}
    \right|
    =
    \left|
        \log\Theta(a_k)-\log\Theta(x)
    \right| 
    \leq
    C|a_k-x| 
    \leq
    C\frac{x^2}{\sqrt{k}}
    \leq
    C\frac{1+x^3}{\sqrt{k}}.
\end{equation}
It follows from \eqref{5.5} and \eqref{5.12} that 
\[
\begin{aligned}
    \log
    \frac{\mathbb{P}(T_k\geq x)}{1-\Phi(x)}
    &=
    O\left(\frac{1+x^3}{\sqrt{k}}\right)
\end{aligned}
\]
uniformly for $0\leq x\leq\alpha\sqrt{k}$. Thus,  \eqref{5.1} holds and 
 \eqref{5.2} follows by applying the same argument to
$-T_k$. 

If $x=o(\sqrt{k})$, then
$x\leq\alpha\sqrt{k}$ for all sufficiently large $k$. Hence the
same estimates hold uniformly for $0\leq x=o(\sqrt{k})$. The proof is complete.\hfill $\Box$
\end{proof}

\par
\vspace{5mm}
 \setcounter{section}{5}
 \setcounter{equation}{0}
 \setcounter{theorem}{0}
 \setcounter{lemma}{0}
 \setcounter{definition}{0}
 \setcounter{corollary}{0}
\noindent {\large \bf 5. Proofs }
 \vspace{3mm}
\par
\textbf{Proof of Proposition \ref{prop:ld}}
Let $a>0$ be the Malthusian growth rate. Then,
$\Ee[ Z(u)]=e^{a u}$. Under supercriticality and \eqref{eq:xlogx},
the Kesten--Stigum theorem \cite{AKN72} gives
\[
e^{-a u}Z(u)\stackrel{u\to\infty}{\longrightarrow} W\quad\text{a.s.}
\quad \text{and} \quad
\Pp(W>0)>0.
\] Choose $\varepsilon>0$ with
$\Pp(W>2\varepsilon)>0$. Since $e^{-a u}Z(u)\to W$ in
distribution, there exist $\kappa>0$ and $u_0>0$ such that
\[
\Pp\big(Z(u)\geq u\big)\geq\kappa,
\qquad u\geq u_0,
\]
where we used that $\varepsilon e^{a u}\geq u$ for all large $u$.
Fix $t\geq2u_0$ and consider the nonempty immigration batches arriving
during $[0,t/2]$. Their number $N_t$ is Poisson with mean
$\rho t/2$. Mark one immigrant in each batch. At time $t$, each marked
individual has evolved for a period $u\in[t/2,t]$, hence for at least
$u_0$; its family therefore exceeds $u\geq t/2$ individuals with
probability at least $\kappa$. Taking $\iota=1/4$, on the event that at
least one marked family exceeds $t/2$ we have $X(t)\geq t/2>\iota t$, since
the total population dominates any single family and all contributions
are nonnegative. Independence of the marked families gives
\[
\Pp\{X(t)\leq \iota t\}
\leq \Ee\big[(1-\kappa)^{N_t}\big]
=\exp\Big\{-\frac{\rho\kappa}{2}\,t\Big\},
\qquad t\geq2u_0,
\]
which is \eqref{as1} with $c_0=\rho\kappa/2$ and a suitable $C_0$. The proof is complete.\hfill $\Box$
\par
 \textbf{Proof of Theorem \ref{thm:cramer}}
Conditionally on $X(t)=k$, by the branching property, $R_{t,h}^{(I)}$ can be rewritten as 
\begin{equation}\label{4.1}
 R_{t,h}^{(I)}\ \stackrel d=\
 \frac{\sum_{i=1}^k(Y_{h,i}-M_h)+(I_h-b_h)}
      {\sqrt{kv_h^2+\tau_h^2}}.                         
\end{equation}
 where $\{Y_{h,i}\}$ are independent of $X(t)$ and have the same distribution. Let 
$$
G_k^{+}(x)=\Pp( R_{t,h}^{(I)}\geq x|X(t)=k) \ \ \text{and} \ \ G_k^{-}(x)=\Pp( R_{t,h}^{(I)}\leq -x|X(t)=k).
$$ 
Note that
 $
 \Ee [e^{\kappa_1Y_{h,1}}]<\infty$ and $\Ee [e^{\kappa_2I_h}]<\infty                  $
 for some $\kappa_1,\kappa_2>0$. By Lemma \ref{lem:conditional}, there is constant $C>0$ such that, uniformly for $0\leq x=o(\sqrt{k})$,
\begin{equation}\label{3.3a}
\begin{split}
\left|\log\dfrac{G_k^{+}(x)}{1-\Phi(x)}\right|+\left|\log\dfrac{G_k^{-}(x)}{\Phi(-x)}\right|\leq C\dfrac{1+x^3}{\sqrt{k}}.
\end{split} 
\end{equation} 
The total probability formula gives 
\begin{equation}\label{3.3}
\begin{split}
\Pp(R_{t,h}^{(I)}\geq x) 
&=\sum_{k=1}^{\infty}\Pp(X(t)=k)G_k^{+}(x)\geq  \sum_{k\geq \iota t}\Pp(X(t)=k)G_k^{+}(x),
\end{split} 
\end{equation}
where $\iota>0$ comes from Assumption \ref{ass:lower}. This together with \eqref{3.3a} implies that
 \begin{equation}\label{3.5}
\begin{split}
\Pp(R_{t,h}^{(I)}\geq x) 
&\geq  (1-\Phi(x))\sum_{k\geq \iota t}\Pp(X(t)=k)e^{-C\dfrac{1+x^3}{\sqrt{k}}}\\
&\geq(1-\Phi(x))e^{-C\dfrac{1+x^3}{\sqrt{t}}}[1-\Pp(X(t)<\iota t)].
\end{split} 
\end{equation}
where $C$ 
changes from line to line.
It follows from Assumption \ref{ass:lower} that for all $0\leq x= o(\sqrt{t})$,
 \begin{equation}\label{3.6}
\begin{split}
\Pp(R_{t,h}^{(I)}\geq x)&\geq   (1-\Phi(x))e^{-C\dfrac{1+x^3}{\sqrt{t}}}[1-C_0e^{-c_0 t}]\\
&\geq   (1-\Phi(x))e^{-C^{\star}\dfrac{1+x^3}{\sqrt{t}}},
\end{split} 
\end{equation}
where $C^{\star}>0$. On the other side, by the total probability formula, \eqref{3.3a} and Assumption \ref{ass:lower},
 \begin{equation*}
\begin{split}
\Pp(R_{t,h}^{(I)}\geq x)&=\sum_{k<\iota t}\Pp(X(t)=k)G_k^{+}(x)+\sum_{ k\geq \iota t}\Pp(X(t)=k)G_k^{+}(x)\\
&\leq  \Pp( X(t)<\iota t)+ (1-\Phi(x))e^{C\dfrac{1+x^3}{\sqrt{t}}}\\
&\leq  C_0e^{-c_0 t} + (1-\Phi(x))e^{C\dfrac{1+x^3}{\sqrt{t}}}.
\end{split} 
\end{equation*}
The standard Mills inequalities give
\begin{equation}\label{3.8a}
 \frac{1}{\sqrt{2\pi}\,(1+x)}e^{-x^2/2}\leq 1-\Phi(x)\leq \frac{1}{\sqrt{2\pi}x}e^{-x^2/2}, \qquad x>0.                              
\end{equation}
Then, the ratio of $C_0e^{-c_0 t}$ to either normal tail is exponentially small. Indeed,
for $0\le x=o(\sqrt t)$, 
\[
\log\frac{1}{1-\Phi(x)}
\le\frac{x^2}{2}+\log(1+x)+O(1)=o(t),
\]
and thus $1-\Phi(x)\ge e^{-o(t)}$. Hence, there is a constant $\hat{C}>0$ such that
 \begin{equation}\label{3.7}
\begin{split}
\Pp(R_{t,h}^{(I)}\geq x)\leq (1-\Phi(x))e^{\hat{C}\dfrac{1+x^3}{\sqrt{t}}}.
\end{split} 
\end{equation}
Combining \eqref{3.6} and \eqref{3.7} together, we obtain \eqref{2.3}.  The proof of \eqref{2.4} is similar and is therefore omitted. In particular, when $x=o(t^{1/6})$, the right-hand sides of \eqref{2.3} and \eqref{2.4} tend to $0$, proving \eqref{2.5}.
The proof is complete.\hfill $\Box$
\par
The proof of Theorem \ref{th2.3} parallels that of Theorem \ref{thm:cramer}. We first work
conditionally on $X(t)=k$, and then decompose according to
$\{X(t)>\iota t\}$ and $\{X(t)\leq \iota t\}$, where the latter event is
controlled by Assumption \ref{ass:lower}. 
\par
 \textbf{Proof of Theorem \ref{th2.3}}
Conditioned on $X(t)=k$, recall from \eqref{4.1} that  $R_{t,h}^{(I)}\ \stackrel d=\
 \frac{\sum_{i=1}^k(Y_{h,i}-M_h)+(I_h-b_h)}
      {\sqrt{kv_h^2+\tau_h^2}}$. 
Since $E\left[X(1)^{2+\delta}\right]<\infty$, we have $E\left[X(s)^{2+\delta}\right]<\infty$ for any $s>0$ and hence 
$E\left[|Y_{h,i}-M_h|^{2+\delta}\right]<\infty$ and $E\left[|I_h-b_h|^{2+\delta}\right]<\infty$. Without loss of generality we may assume $\delta\in (0,1]$, since a larger $\delta$ only strengthens the moment assumption. By \cite[Theorem 2.1]{JSW2003}, 
\begin{equation*}
\begin{split}
\left|\log\dfrac{\Pp(R_{t,h}^{(I)}\geq x)}{1-\Phi(x)}\right|\leq C\dfrac{1+x^{2+\delta}}{k^{\delta/2}}\qquad \text{and} \qquad \left|\log\dfrac{\Pp(R_{t,h}^{(I)}\leq -x)}{\Phi(-x)}\right|\leq C\dfrac{1+x^{2+\delta}}{k^{\delta/2}}
\end{split} 
\end{equation*}
hold uniformly for $0\leq x=o(\sqrt{k})$. The remainder of the proof is similar to that of Theorem \ref{thm:cramer} and is therefore omitted.
 The proof is complete.\hfill $\Box$
 \par
 \textbf{Proof of Corollary \ref{cor:mdp}}
We first show the right-hand side of \eqref{2.8a}, that is, for each Borel set $B\subset\mathbb{R}$,
\begin{align*}
\limsup_{t\to\infty}
\frac{1}{a_t^2}
\log\mathbb{P}\left(
\frac{R_{t,h}^{(I)}}{a_t}\in B
\right)
\leq
-\inf_{x\in\overline{B}}\frac{x^2}{2}.
\end{align*}
 If $B=\varnothing$, then the upper bound follows from the conventions
$\log 0:=-\infty$ and $\inf\varnothing:=+\infty$.  Suppose that
$B\ne\varnothing$, and let $d:=\inf_{x\in B}|x|$. Then
$
d=\inf_{x\in \overline{B}}|x|
$
and thus
\[
 \mathbb{P}\left(\frac{R_{t,h}^{(I)}}{a_t}\in B\right)
 \le \mathbb{P}(|R_{t,h}^{(I)}|\ge a_td).
\]
For $d>0$, applying estimates in \eqref{2.3}, together with
$1-\Phi(a_td)\le \exp(-a_t^2d^2/2)$, yields
\begin{equation*}
 \log \Pp(|R_{t,h}^{(I)}|\geq a_td)
 \leq \log2-\frac{a_t^2d^2}{2}
 +C\left(\frac{1+a_t^3d^3}{\sqrt t}\right),
\end{equation*}
where $C$ is a positive constant. After division by $a_t^2$, the remainder tends to zero. Indeed, 
\[
a_t\to\infty,\qquad \frac{a_t}{\sqrt t}\to0,
 \qquad
 \frac{1+a_t^3}{a_t^2\sqrt t}\to0 \qquad
  \text{as} \ t\to\infty.
\]
This implies that the upper limit is at most $-d^2/2=-\inf_{x\in\overline{B}}\frac{x^2}{2}$.
If $d=0$, 
\[
\limsup_{t\to\infty} \frac{1}{a_t^2}\log\mathbb{P}\left(\frac{R_{t,h}^{(I)}}{a_t}\in B\right)
 \le \limsup_{t\to\infty} \frac{1}{a_t^2}\log\mathbb{P}(|R_{t,h}^{(I)}|\ge 0)= 0.
\]
\par
Next, we will show that 
\begin{align*}
-\inf_{x\in B^\circ}\frac{x^2}{2}
\leq
\liminf_{t\to\infty}
\frac{1}{a_t^2}
\log\mathbb{P}\left(
\frac{R_{t,h}^{(I)}}{a_t}\in B
\right).
\end{align*}
Write $I(x)=\frac{x^2}{2}$. If $B^{\circ}=\varnothing$, the lower bound is trivial. Suppose that
$B^{\circ}\ne\varnothing$. Fix
$\eta>0$ and choose a nonzero $x_0\in B^{\circ}$ such that
\begin{equation}\label{eq:near-min}
 I(x_0)\le\inf_{x\in B^{\circ}}I(x)+\eta.
\end{equation}
 First suppose $x_0>0$.  Choose
\[
 0<r<\min\bigl\{x_0,d(x_0,(B^{\circ})^c)\bigr\},
\]
where $d(x_0,(B^{\circ})^c)=\inf\{d(x_0,y)|y\in(B^{\circ})^c\}$.
Then $(x_0-r,x_0+r]\subset B^{\circ}$, and hence
\begin{equation}
\begin{split} 
 \Pp\left(\frac{R_{t,h}^{(I)}}{a_t}\in B\right)
 \geq \Pp(R_{t,h}^{(I)}\ge a_t(x_0-r))
       -\Pp(R_{t,h}^{(I)}\ge a_t(x_0+r)).                 \label{eq:tail-diff} 
\end{split}
\end{equation}
Let $u=x_0-r>0$ and $v=x_0+r>u$.  We now show that the second probability on the right-hand side of
\eqref{eq:tail-diff} is negligible relative to the first.  Set
\[
 \Pp_t(w):=\Pp(R_{t,h}^{(I)}\ge a_tw),\qquad w>0.
\]
By \eqref{2.3},
\begin{equation*}\label{eq:tail-representation}
 \Pp_t(w)=[1-\Phi(a_tw)]\exp\{R_t(w)\},
\end{equation*}
where, for each fixed $w>0$,
\begin{equation}\label{eq:R-bound}
 |R_t(w)|\le C\left(
 \frac{1+a_t^3w^3}{\sqrt t}\right).
\end{equation}
Obviously,
\begin{equation}\label{eq:log-tail-ratio}
 \log\frac{\Pp_t(v)}{\Pp_t(u)}
 =\log\frac{1-\Phi(a_tv)}{1-\Phi(a_tu)}
   +R_t(v)-R_t(u).
\end{equation}
By \eqref{3.8a},
\begin{align*}
 \log\frac{1-\Phi(a_tv)}{1-\Phi(a_tu)}
 &\le-\frac{a_t^2(v^2-u^2)}2
 +\log\frac{1+a_tu}{a_tv}.                         \label{eq:mills-ratio}
\end{align*}
Since $u$ and $v$ are fixed positive constants,
\[
 \log\frac{1+a_tu}{a_tv}=O(\log(1+a_t))=o(a_t^2).
\]
Moreover, \eqref{eq:R-bound} and $a_t/\sqrt t\to0$ give
\begin{align*}
 \frac{|R_t(w)|}{a_t^2}
 &\le C\left(
 \frac{1}{a_t^2\sqrt t}+\frac{a_t}{\sqrt t}
 \right)\longrightarrow0.
\end{align*}
 Substituting these estimates into
\eqref{eq:log-tail-ratio}, we obtain
\begin{equation}\label{eq:ratio-exp}
 \log\frac{\Pp_t(v)}{\Pp_t(u)}
 \le-\frac{a_t^2(v^2-u^2)}2+o(a_t^2).
\end{equation}
Notice that
\[
 v^2-u^2=(x_0+r)^2-(x_0-r)^2=4x_0r>0.
\]
As $a_t\to\infty$, the right-hand side of \eqref{eq:ratio-exp} tends to
$-\infty$.  Hence
\begin{equation*}\label{eq:tail-ratio-zero}
 \frac{\Pp_t(v)}{\Pp_t(u)}\rightarrow0\ \ \ \text{as} \ t\to\infty.
\end{equation*}
 In particular, for all sufficiently large $t$,
\[
 \Pp_t(v)\le\frac{1}{2}\Pp_t(u).
\]
It now follows from \eqref{eq:tail-diff} that
\begin{equation}
\Pp\left(\frac{R_{t,h}^{(I)}}{a_t}\in B\right)
 \ge \Pp_t(u)-\Pp_t(v)
 =\Pp_t(u)\left(1-\frac{\Pp_t(v)}{\Pp_t(u)}\right)
 \ge\frac12\Pp_t(u).                                  \label{eq:half-tail}
\end{equation}
Applying \eqref{2.3} and \eqref{3.8a} to $\Pp_t(u)$
yields
\[
 \log \Pp_t(u)
 \ge-\frac{a_t^2u^2}{2}-\log\{\sqrt{2\pi}(1+a_tu)\}-|R_t(u)|.
\]
Combining this inequality with \eqref{eq:half-tail}, dividing by $a_t^2$,
and using $|R_t(u)|=o(a_t^2)$ and
$\log(1+a_tu)=o(a_t^2)$, we obtain
\[
 \liminf_{t\to\infty}\frac1{a_t^2}
 \log \Pp\left(\frac{R_{t,h}^{(I)}}{a_t}\in B\right)
 \ge-\frac{u^2}{2}=-\frac{(x_0-r)^2}{2}.
\]
Letting $r\downarrow0$ and then $\eta\downarrow0$, and using
\eqref{eq:near-min}, proves the lower bound.  For $x_0<0$, the same proof
uses the left-tail estimate and an interval around $x_0$. This proves \eqref{2.8a}. The proof is complete.\hfill $\Box$
\par
 \textbf{Proof of Corollary \ref{cor:be}}
Conditionally on $X(t)=k$, \eqref{4.1} expresses
$R^{(I)}_{t,h}$ as the standardized sum of the independent, centered
variables $Y_{h,1}-M_h,\ldots,Y_{h,k}-M_h,I_h-b_h$, with total variance
$kv_h^2+\tau_h^2$. By the Berry--Esseen theorem for independent, not
necessarily identically distributed summands \cite{Petrov1975}, there
is a universal constant $C>0$ such that, for every $k\geq1$,
\[
\sup_{x\in\R}\big|\Pp(R^{(I)}_{t,h}\leq x\mid X(t)=k)-\Phi(x)\big|
\leq
C\,\frac{k\E[|Y_{h,1}-M_h|^3]+\E[|I_h-b_h|^3]}{(kv_h^2+\tau_h^2)^{3/2}}
\leq\frac{C_h'}{\sqrt{k}},
\]
since the numerator is at most $C_1k+C_2$ and
$kv_h^2+\tau_h^2\geq kv_h^2$.
It follows that
\[
\begin{aligned}
\sup_{x\in\R}\big|\Pp(R^{(I)}_{t,h}\leq x)-\Phi(x)\big|
&=\sup_{x\in\R}\big|\Ee\big[\Pp(R^{(I)}_{t,h}\leq x\mid X(t))-\Phi(x)\big]\big|\\
&\leq
 \sup_{x\in\R}\sum_{k}\big|\Pp(R^{(I)}_{t,h}\leq x\mid X(t)=k)-\Phi(x)\big|\Pp(X(t)=k)\\
 &\leq
 \sum_{k}\sup_{x\in\R}\big|\Pp(R^{(I)}_{t,h}\leq x\mid X(t)=k)-\Phi(x)\big|\Pp(X(t)=k)\\
 &\leq
 \sum_{k>\iota t}\frac{C_h'}{\sqrt{k}}\Pp(X(t)=k)+\sum_{k\leq \iota t}\Pp(X(t)=k)
\end{aligned}
\]
By Assumption \ref{ass:lower}  and
$e^{-c_0t}=o(t^{-1/2})$,
\[
\begin{aligned}
\sup_{x\in\R}\big|\Pp(R^{(I)}_{t,h}\leq x)-\Phi(x)\big|
\leq\frac{C_h'}{\sqrt{\iota t}}+C_0e^{-c_0t}
\leq\frac{C_h}{\sqrt{t}}.
\end{aligned}
\]
The proof of \eqref{eq:be} is complete.\hfill $\Box$
 \par
In the proof of Theorem \ref{thm:weighted}, we make use of the following lemma which gives a Cram\'er moderate deviation result for martingales. See Theorems 2.1 and 2.2 of Fan et al. \cite{FanGramaLiu2013}.
Let $(\xi_{i}, \mathcal{F}_i)_{1\le i\le n}$ be a finite sequence of martingale differences. In the sequel we shall use the following conditions:

(A1) There exists a number $\epsilon_n \in (0, \tfrac12]$ such that
\[
\big|\mathbb{E}[\xi_i^k \mid \mathcal{F}_{i-1}]\big| \le \frac12 k!\epsilon_n^{k-2}\mathbb{E}[\xi_i^2 \mid \mathcal{F}_{i-1}],
\quad \text{for all } k \ge 3 \text{ and } 1 \le i \le n;
\]

(A2) There exists a number $\delta_n \in [0, \tfrac12]$ such that
\[
\Big| \sum_{i=1}^n \mathbb{E}[\xi_i^2 \mid \mathcal{F}_{i-1}] - 1 \Big| \le \delta_n^2.
\]

\begin{lemma}\label{le4.3} Assume conditions (A1) and (A2). Then there exists an absolute constant $\alpha \in (0,1)$ such that for all $0 \le x \le \alpha \epsilon_n^{-1}$ and $\delta_n \le \alpha$,
\[
\left| \log \frac{\mathbb{P}\big(\sum_{i=1}^n \xi_i \ge x\big)}{1 - \Phi(x)} \right|
\le C_\alpha \Big( x^3 \epsilon_n + x^2 \delta_n^2 + (1+x)\big(\epsilon_n |\log \epsilon_n| + \delta_n\big) \Big)
\]
and
\[
\left| \log \frac{\mathbb{P}\big(\sum_{i=1}^n \xi_i \le -x\big)}{\Phi(-x)} \right|
\le C_\alpha \Big( x^3 \epsilon_n + x^2 \delta_n^2 + (1+x)\big(\epsilon_n |\log \epsilon_n| + \delta_n\big) \Big),
\]
where the constant $C_\alpha$ does not depend on $(\xi_i, \mathcal{F}_i)_{i=0,\dots,n}$, $n$ and $x$.
\end{lemma}
\par
 \textbf{Proof of Theorem \ref{thm:weighted}}
For $j=0,\ldots,n-1$, set
\[
    \xi_{j+1}
    =
    \frac{D_{j+1}}{\sqrt{nV_j}},
    \qquad
    \mathcal{G}_j=\mathcal{F}_{t_j}.
\]
Then, by \eqref{2.12},
\begin{equation*}\label{4.14}
 H_{t_0,n,h}^{(I)}
    =
    \sum_{j=0}^{n-1}\xi_{j+1}.
\end{equation*}  
We note that 
$(\xi_{j+1},\mathcal{G}_{j+1})_{0\leq j\leq n-1}$
satisfies the conditions required for the Cram\'er expansion for
martingales under Bernstein's condition, see Fan, Grama and Liu
\cite{FanGramaLiu2013}.
Indeed, $\xi_j$ is $\mathcal{G}_j$-measurable, and $\mathbb{E}[|\xi_{j}|]<\infty$ by \eqref{2.13}.
By \eqref{2.11},
$
    \mathbb{E}[D_{j+1}\mid\mathcal{G}_j]=0.
$
Since $V_j$ is $\mathcal{G}_j$-measurable and $V_j>0$, it follows
that
\begin{equation*}\label{4.15}
    \mathbb{E}[\xi_{j+1}\mid\mathcal{G}_j]
    =
    \frac{1}{\sqrt{nV_j}}
    \mathbb{E}[D_{j+1}\mid\mathcal{G}_j]
    =0.
\end{equation*}
By \eqref{2.11},
$
    \mathbb{E}[D_{j+1}^2\mid\mathcal{G}_j]
    =
    V_j,
$ 
which implies that
\begin{equation}\label{4.16}
    \mathbb{E}[\xi_{j+1}^2\mid\mathcal{G}_j]
    =
    \frac{
        \mathbb{E}[D_{j+1}^2\mid\mathcal{G}_j]
    }{nV_j}  
    =
    \frac1n.
\end{equation}
Therefore, the predictable quadratic variation of
$H_{t_0,n,h}^{(I)}$ is deterministic and satisfies
\begin{equation*}\label{4.17}
    \left\langle H^{(I)}\right\rangle_n
    :=
    \sum_{j=0}^{n-1}
    \mathbb{E}[\xi_{j+1}^2\mid\mathcal{G}_j] 
    =
    \sum_{j=0}^{n-1}\frac1n
    =1.
\end{equation*}
Thus the quadratic-variation error appearing in the martingale
Cram\'er expansion is identically zero. We now verify the conditional Bernstein condition. By Assumption
2, for every integer $r\geq3$,
\begin{equation*}\label{4.18}
    \left|
    \mathbb{E}
    \left[
        \left.
        \left(
            \frac{D_{j+1}}{\sqrt{V_j}}
        \right)^r
        \right|
        \mathcal{G}_j
    \right]
    \right|
    \leq
    \frac12 r!K_h^{\,r-2}.
\end{equation*}
Since
$
    \xi_{j+1}
    =
    \frac1{\sqrt n}
    \frac{D_{j+1}}{\sqrt{V_j}},
$
we obtain
\begin{align*}\label{4.19}
    \left|
    \mathbb{E}
    \left[
        \xi_{j+1}^r
        \mid\mathcal{G}_j
    \right]
    \right|
    \leq\frac12 r!
    \frac{K_h^{\,r-2}}{n^{r/2}}                                
    =\frac12 r!
    \left(\frac{K_h}{\sqrt n}\right)^{r-2}
    \frac1n.
\end{align*}
It follows from \eqref{4.16} that
\begin{equation*}\label{4.20}
    \left|
    \mathbb{E}
    \left[
        \xi_{j+1}^r
        \mid\mathcal{G}_j
    \right]
    \right|
    \leq
    \frac12 r!
    \left(\frac{K_h}{\sqrt n}\right)^{r-2}
    \mathbb{E}
    \left[
        \xi_{j+1}^2
        \mid\mathcal{G}_j
    \right],
    \qquad r\geq3.
\end{equation*}
Hence $(\xi_{j},\mathcal{G}_{j})_{1\leq j\leq n}$ satisfies the conditions (A1) and (A2) with parameters
\begin{equation*}\label{4.21}
    \epsilon_n=\frac{K_h}{\sqrt n},
    \qquad
    \delta_n=0,
\end{equation*}
where $\delta_n$ measures the deviation of the predictable
quadratic variation from one. Applying Lemma \ref{le4.3} to $(\xi_{j},\mathcal{G}_{j})_{1\leq j\leq n}$, gives
\begin{align*}\label{22}
    \left|
        \log
        \frac{
            \mathbb{P}(H_{t_0,n,h}^{(I)}\geq x)
        }{
            1-\Phi(x)
        }
    \right|
    &\leq
    C_h
    \left\{
        x^3\epsilon_n
        +(1+x)\epsilon_n
        \left|\log\epsilon_n\right|
    \right\}.
\end{align*}
Since $K_h$ is fixed,
$
    |\log\epsilon_n|
    =
    \left|
        \log K_h-\frac12\log n
    \right|
    =
    O(\log n).
$
It follows that
\begin{equation}\label{4.23}
    \left|
        \log
        \frac{
            \mathbb{P}(H_{t_0,n,h}^{(I)}\geq x)
        }{
            1-\Phi(x)
        }
    \right|
    \leq
    C_h
    \left\{
        \frac{x^3}{\sqrt n}
        +
        (1+x)\frac{\log n}{\sqrt n}
    \right\},
\end{equation}
uniformly in $t_0\geq0$ and in the admissible range of $x$.
In particular, the estimate holds uniformly for
\[
    0\leq x=o(\sqrt n).
\]

For the lower tail, apply the same argument to
$-\xi_{j+1}$. The martingale difference property, the predictable
quadratic variation, and the conditional Bernstein condition are
unchanged. Therefore,
\begin{equation}\label{4.24}
    \left|
        \log
        \frac{
            \mathbb{P}(H_{t_0,n,h}^{(I)}\leq -x)
        }{
            \Phi(-x)
        }
    \right|
    \leq
    C_h
    \left\{
        \frac{x^3}{\sqrt n}
        +
        (1+x)\frac{\log n}{\sqrt n}
    \right\}.
\end{equation}
If
$
    0\leq x=o(n^{1/6}),
$
then
$
    \frac{x^3}{\sqrt n}=o(1).$
Moreover,
\[
    \frac{(1+x)\log n}{\sqrt n}
    =
    o\left(
        \frac{n^{1/6}\log n}{n^{1/2}}
    \right)
    =
    o\left(
        \frac{\log n}{n^{1/3}}
    \right)
    =
    o(1).
\]
Thus the right-hand sides of \eqref{4.23} and \eqref{4.24} tend to zero.
Exponentiating the corresponding logarithmic estimates yields
\[
    \frac{
        \mathbb{P}(H_{t_0,n,h}^{(I)}\geq x)
    }{
        1-\Phi(x)
    }
    =
    1+o(1)
    \quad
\text{and}
\quad
    \frac{
        \mathbb{P}(H_{t_0,n,h}^{(I)}\leq-x)
    }{
        \Phi(-x)
    }
    =
    1+o(1),
\]
uniformly in $t_0\geq0$ and for
$0\leq x=o(n^{1/6})$. This completes the proof.\hfill $\Box$
\par
 \textbf{Proof of Corollary \ref{cor:3.1}}
Apply \eqref{2.14}-\eqref{2.15} at $x=a_ny$.  The error divided by
$a_n^2$ is $O(a_n/\sqrt n)+o(1)$, uniformly for fixed $y$.  The standard
one-dimensional tail argument gives the upper bound on closed sets and the
lower bound on open intervals, hence \eqref{2.17}. \hfill $\Box$

 \textbf{Proof of Proposition \ref{prop:pilot}}
For $\widehat{b}_h$, the classical Cram\'er bound applied to the
centered i.i.d.\ sum $m(\widehat{b}_h-b_h)$ with exponential moments
(see, e.g., \cite[Chap.~VIII]{Petrov1975}) gives, for $0\leq y\leq c\sqrt{m}$,
\[
\mathbb{P}\big(\sqrt{m}\,|\widehat{b}_h-b_h|\geq y\big)\leq 2e^{-cy^2}.
\]
Taking $y=m^{1/6}$ yields \eqref{eq:pilotconc} with
$\varepsilon_m=m^{-1/3}$. For the empirical variances, write
\[
\widehat{\tau}_h^2-\tau_h^2
=\frac1m\sum_{j=1}^m\big[(I_h^{(j)}-b_h)^2-\tau_h^2\big]
-\big(\widehat{b}_h-b_h\big)^2.
\]
By a union bound, $\Pp(|\widehat{\tau}_h^2-\tau_h^2|>\varepsilon_m)$ is at
most the sum of the probabilities that the two terms on the right-hand side
exceed $\varepsilon_m/2$ in absolute value.
The first term is an average of centered variables whose tails are
sub-exponential of order $1/2$, since $I_h$ has an exponential moment and hence
$\Pp((I_h-b_h)^2>u)\leq Ce^{-c\sqrt{u}}$. By Bernstein's inequality for sums
of independent $\alpha$-sub-exponential random variables \cite{GSS2021},
\[
\Pp\Big(\Big|\frac1m\sum_{j=1}^m\big[(I_h-b_h)^2-\tau_h^2\big]\Big|
>\frac{\varepsilon_m}{2}\Big)
\leq2\exp\Big\{-c'\min\Big(\frac{m\varepsilon_m^2}{4},
\sqrt{\frac{m\varepsilon_m}{2}}\,\Big)\Big\},
\]
and with $\varepsilon_m=m^{-1/3}$ both exponents are of order $m^{1/3}$.
As for the second term, $(\widehat{b}_h-b_h)^2>\varepsilon_m/2$ implies
$|\widehat{b}_h-b_h|>\sqrt{\varepsilon_m/2}>\varepsilon_m$ for all large
$m$. Hence, by the sub-gaussian bound for $\widehat{b}_h-b_h$ established
above,
\[
\mathbb{P}\big((\widehat{b}_h-b_h)^2>\varepsilon_m/2\big)
\leq \mathbb{P}\big(|\widehat{b}_h-b_h|>\varepsilon_m\big)
\leq 2e^{-c m\varepsilon_m^2}=2e^{-cm^{1/3}}.
\]
Combining the two estimates gives
$\Pp\big(|\widehat{\tau}_h^2-\tau_h^2|>\varepsilon_m\big)
\leq Ce^{-cm^{1/3}}$.
The argument for $\widehat{v}_h^2$ is identical. The proof is complete.\hfill $\Box$

 \textbf{Proof of Theorem \ref{thm:stud}}
Let
\[
D=X(t+h)-M_hX(t)-b_h,\quad
V=v_h^2X(t)+\tau_h^2,\quad
\widehat{V}=\widehat{v}_h^2X(t)+\widehat{\tau}_h^2,
\]
and $\Delta_b=\widehat{b}_h-b_h$, $\Delta_v=\widehat{v}_h^2-v_h^2$,
$\Delta_\tau=\widehat{\tau}_h^2-\tau_h^2$. Then,
$R^{(I)}_{t,h}=D/\sqrt{V}$ and  by \eqref{eq:stud},
\[
\widehat{R}^{(I)}_{t,h}
=\frac{X(t+h)-M_hX(t)-\widehat{b}_h}{\sqrt{\widehat{V}}}=\Big(R^{(I)}_{t,h}-\frac{\Delta_b}{\sqrt{V}}\Big)
\Big(\frac{\widehat{V}}{V}\Big)^{-1/2}.
\]
It is clear that
\begin{equation}\label{eq:pert}
\frac{|\Delta_b|}{\sqrt{V}}\leq\frac{|\Delta_b|}{\tau_h},
\qquad
\Big|\frac{\widehat{V}}{V}-1\Big|
\leq\frac{|\Delta_v|X(t)+|\Delta_\tau|}{v_h^2X(t)+\tau_h^2}
\leq\frac{|\Delta_v|}{v_h^2}+\frac{|\Delta_\tau|}{\tau_h^2}.
\end{equation}
Let
\[
G_t=\big\{X(t)>\iota t,\ \max_{\theta}|\widehat{\theta}-\theta|\leq\varepsilon_m\big\},
\]
where $\theta\in\{b_h,v_h^2,\tau_h^2\}$.
By Assumptions \ref{ass:lower} and \ref{ass:pilot},
\begin{equation}\label{eq:bad}
\Pp(G_t^c)\leq C_0e^{-c_0t}+3C_\star e^{-c_\star m^{1/3}}.
\end{equation}
On $G_t$, the bounds \eqref{eq:pert} give
$|\Delta_b|/\sqrt{V}\leq\varepsilon_m/\tau_h$ and
$|\widehat{V}/V-1|\leq C\varepsilon_m$. For $\varepsilon_m\leq \frac{1}{2C}$, write 
$$
\Big(\frac{\widehat{V}}{V}\Big)^{-1/2}=\Big(1+\frac{\widehat{V}}{V}-1\Big)^{-1/2}=1+O\Big(\Big(\frac{\widehat{V}}{V}-1\Big)\Big)
$$
since
$(1+u)^{-1/2}=1+O(u)$ for $|u|\leq1/2$. We obtain, on $G_t$,
\begin{equation}
\label{eq:pertbound}
\big|\widehat{R}^{(I)}_{t,h}-R^{(I)}_{t,h}\big|
\leq\Big|R^{(I)}_{t,h}\Big|\Big|O\Big(\Big(\frac{\widehat{V}}{V}-1\Big)\Big)\Big|+\Big|\frac{\Delta_b}{\sqrt{V}}\Big|\Big|\Big[1+O\Big(\Big(\frac{\widehat{V}}{V}-1\Big)\Big)\Big]\Big|
\leq C\,\varepsilon_m\big(1+|R^{(I)}_{t,h}|\big).
\end{equation}
We now compare the upper tails of $\widehat{R}$ and $R$, where we write
$R=R^{(I)}_{t,h}$ and $\widehat{R}=\widehat{R}^{(I)}_{t,h}$. On the event
$G_t$, the perturbation bound \eqref{eq:pertbound} gives
$|\widehat{R}-R|\leq C\varepsilon_m(1+|R|)$. Suppose that $\widehat{R}$ and
$R$ lie on opposite sides of $x$, i.e.\ $\widehat{R}\geq x>R$ or
$R\geq x>\widehat{R}$. Then $|R-x|\leq|\widehat{R}-R|$, and the triangle
inequality gives $|R|\leq x+|R-x|$ since $x\geq0$. Substituting into the
perturbation bound,
\[
|R-x|\leq|\widehat{R}-R|\leq C\varepsilon_m\big(1+x+|R-x|\big).
\]
Since $\varepsilon_m\to0$, we have $C\varepsilon_m\leq1/2$ for all large
$m$. Solving this inequality for $|R-x|$ yields
\[
|R-x|\leq\frac{C\varepsilon_m}{1-C\varepsilon_m}\,(1+x)
\leq 2C\varepsilon_m(1+x)=:\eta_x.
\]
This shows that on $G_t$ the two statistics cannot lie on opposite sides of
$x$ at a distance larger than $\eta_x$. It follows that
\[
\{R\geq x+\eta_x\}\cap G_t\subseteq\{\widehat{R}\geq x\},
\qquad
\{\widehat{R}\geq x\}\cap G_t\subseteq\{R\geq x-\eta_x\}.
\]
Taking probabilities and using
$\mathbb{P}(A)\leq\mathbb{P}(A\cap G_t)+\mathbb{P}(G_t^c)$, we obtain
\begin{equation}\label{eq:sandwich}
\mathbb{P}(R\geq x+\eta_x)-\mathbb{P}(G_t^c)
\leq\mathbb{P}(\widehat{R}\geq x)
\leq\mathbb{P}(R\geq x-\eta_x)+\mathbb{P}(G_t^c).
\end{equation}

It remains to compare the three ingredients with $1-\Phi(x)$.
We first compare the normal factors in \eqref{eq:sandwich}. We note that $(\log(1-\Phi))'(z)=-\phi(z)/(1-\Phi(z))=:-h(z)$. Since $h(z)-z$ is decreasing in $z$, we have $h(z)\leq z+h(0)=z+\sqrt{2/\pi}\leq1+z$ for
$z\geq0$, while $h(z)\leq\sqrt{2/\pi}$ for $z<0$.
  Hence, $h(z)\leq C(1+z_{+})$ for all
$z\in\mathbb{R}$, where $z_{+}=\max\{z,0\}$. Since $x=o(m^{1/6})$ and $\varepsilon_m=O(m^{-1/3})$,
\[
\eta_x=2C(1+x)\varepsilon_m=o\big(m^{1/6}\,m^{-1/3}\big)=o(1),
\]
which implies  that $\eta_x\leq1$ for all large $m$. By the mean value
theorem, for some $\xi_{\pm}$ between $x$ and $x\pm\eta_x$,
\[
\Big|\log\frac{1-\Phi(x\pm\eta_x)}{1-\Phi(x)}\Big|
=h(\xi_{\pm})\,\eta_x
\leq C(1+x+\eta_x)\,\eta_x
\leq \bar{C}(1+x)^2\varepsilon_m,
\]
where the last step uses $\eta_x=2C(1+x)\varepsilon_m$ and $\eta_x\leq1$.
Since $x=o(m^{1/6})$ implies $x^2=o(m^{1/3})$, we derive
\begin{equation}\label{eq:phip}
1-\Phi(x\pm\eta_x)=(1-\Phi(x))\,e^{O((1+x)^2\varepsilon_m)}
=(1-\Phi(x))(1+o(1)).
\end{equation}

We next estimate the tail probabilities of $R$ in \eqref{eq:sandwich}.
Since $\eta_x=o(1)$, we have $x\pm\eta_x=x(1+o(1))=o(t^{1/6})$. Theorem \ref{thm:cramer} applies at the points $x\pm\eta_x$ (if
$x-\eta_x<0$, the bound below holds trivially since then
$1-\Phi(x-\eta_x)\geq1/2$). This gives
\begin{equation}\label{eq:cramerapp}
\mathbb{P}(R\geq x\pm\eta_x)
=(1-\Phi(x\pm\eta_x))\,
\exp\Big\{O\Big(\frac{1+(x\pm\eta_x)^3}{\sqrt{t}}\Big)\Big\}
=(1-\Phi(x\pm\eta_x))(1+o(1)).
\end{equation}
By \eqref{eq:bad} and the Mills inequality $1-\Phi(x)\geq c(1+x)^{-1}e^{-x^2/2}$, we obtain
\[
\frac{\mathbb{P}(G_t^c)}{1-\Phi(x)}
\leq C(1+x)e^{x^2/2}\Big(C_0e^{-c_0t}
+3C_\star e^{-c_\star m^{1/3}}\Big).
\]
Since $x^2=o(t^{1/3})$ and $x^2=o(m^{1/3})$, we have
$
(1+x)\exp\Big\{\frac{x^2}{2}-c_0t\Big\}
=\exp\big\{-c_0t(1+o(1))\big\}=o(1)
$ and
$(1+x)\exp\Big\{\frac{x^2}{2}-c_\star m^{1/3}\Big\}
=\exp\big\{-c_\star m^{1/3}(1+o(1))\big\}=o(1).
$
Hence $\mathbb{P}(G_t^c)/(1-\Phi(x))=o(1)$.
This together with \eqref{eq:sandwich}--\eqref{eq:cramerapp} implies 
\[
\mathbb{P}(\widehat{R}\geq x)
\leq(1-\Phi(x-\eta_x))(1+o(1))+\mathbb{P}(G_t^c)
=(1-\Phi(x))(1+o(1)).
\]
The left half of \eqref{eq:sandwich} yields the lower bound in the same way. The
lower tail is analogous, with $\Phi(-x)$ in place of $1-\Phi(x)$. The proof is complete.\hfill $\Box$
\par

\textbf{Proof of Proposition \ref{prop:ci}}
Write $V_t=v_h^2X(t)+\tau_h^2$ and $z_t=z_{1-\gamma_t/2}$.
By \eqref{eq:est} and \eqref{1.3},
\[
R^{(I)}_{t,h}
=\frac{X(t)\big(\widehat{M}^{(I)}_{t,h}-M_h\big)}{\sqrt{V_t}},
\]
and hence
\begin{equation}\label{eq:pivot}
\big\{M_h\in I_t\big\}
=\Big\{\big|\widehat{M}^{(I)}_{t,h}-M_h\big|
\leq\frac{z_t\sqrt{V_t}}{X(t)}\Big\}
=\big\{|R^{(I)}_{t,h}|\leq z_t\big\}.
\end{equation}
We note that
$1-\Phi(z)\leq\tfrac12e^{-z^2/2}$ for $z\geq0$
since $\Theta(z)=e^{z^2/2}[1-\Phi(z)]$ is decreasing and
$\Theta(0)=1/2$. Thus,
\[
\frac{\gamma_t}{2}=1-\Phi(z_t)\leq\tfrac12e^{-z_t^2/2}.
\]
This together with $|\log\gamma_t|=o(t^{1/3})$
implies that
\[
z_t\leq\sqrt{2\,|\log\gamma_t|}=o\big(t^{1/6}\big).
\]
By Theorem \ref{thm:cramer}, 
\[
\Pp\big(|R^{(I)}_{t,h}|>z_t\big)
=2\big(1-\Phi(z_t)\big)\big(1+o(1)\big)
=\gamma_t\big(1+o(1)\big)
\]
uniformly for $0\leq z_t=o(t^{1/6})$ as $t\to\infty$.
Combining this with \eqref{eq:pivot} gives \eqref{eq:cov}.

If Assumption \ref{ass:pilot} holds, write $\widehat V_t=\widehat v_h^2X(t)+\widehat\tau_h^2$ and
$\widetilde M_{t,h}=[X(t+h)-\widehat b_h]/X(t)$. 
Then
\[
\big\{M_h\in\widehat I_t\big\}
=\Big\{\big|\widetilde M_{t,h}-M_h\big|
\leq\frac{z_t\sqrt{\widehat V_t}}{X(t)}\Big\}
=\big\{|\widehat R^{(I)}_{t,h}|\leq z_t\big\}.
\]
Since $|\log\gamma_t|=o(\min\{t,m\}^{1/3})$ implies
$z_t=o(\min\{t,m\}^{1/6})$, Theorem \ref{thm:stud} applies at $z_t$ and
gives
$\Pp\big(|\widehat R^{(I)}_{t,h}|>z_t\big)=\gamma_t\big(1+o(1)\big)$,
which proves the claim for $\widehat I_t$. The proof is complete.\hfill $\Box$


\end{document}